\documentclass[11pt]{amsart}
\usepackage[OT1]{fontenc}

\usepackage{amsmath,amssymb,amsthm,mathtools}
\usepackage{slashed}
\usepackage{geometry}
\usepackage[american]{babel}
\usepackage{setspace}
\usepackage[dvipsnames]{xcolor}
\usepackage{tikz}
\usepackage{hyperref}
\hypersetup{colorlinks=true,linktocpage=true,citecolor=blue,linkcolor=blue,urlcolor=blue}
\hypersetup{
  pdftitle={A spinor proof of the stable Bernstein theorem in four-dimensional Euclidean space},
  pdfkeywords={Stable minimal hypersurfaces, Bernstein theorem, twisted Dirac operator, Callias index, spectral band inequalities}
}

\theoremstyle{plain}
\newtheorem{theorem}{Theorem}[section]
\newtheorem{mainthm}{Theorem}

\newtheorem{lemma}[theorem]{Lemma}
\newtheorem{proposition}[theorem]{Proposition}

\theoremstyle{definition}

\newtheorem{remark}[theorem]{Remark}

\numberwithin{equation}{section}

\newcommand{\sbmR}{\mathbf{R}}
\newcommand{\sbmZ}{\mathbf{Z}}
\newcommand{\sbmSc}{\operatorname{scal}}
\newcommand{\sbmVol}{\operatorname{Vol}}
\newcommand{\sbmDiv}{\operatorname{div}}
\newcommand{\sbmInd}{\operatorname{ind}}
\newcommand{\sbmsupp}{\operatorname{supp}}
\newcommand{\sbmarsinh}{\operatorname{arsinh}}
\newcommand{\sbmdd}{\mathrm{d}}
\newcommand{\sbmii}{\sqrt{-1}}
\newcommand{\sbmdv}{\,\sbmdd V_g}
\newcommand{\sbmdtildeg}{\,\sbmdd V_{\widetilde{g}}}
\newcommand{\sbmdV}{\,\sbmdd V_{g_V}}

\begin{document}
\raggedbottom

\title[A spinor proof of the stable Bernstein theorem]{A spinor proof of the stable Bernstein theorem in $\sbmR^4$}

\author{Daoqiang Liu}
\address{Chern Institute of Mathematics \& LPMC, Nankai University, Tianjin 300071, China}
\email{\href{mailto:dqliu@nankai.edu.cn}{dqliu@nankai.edu.cn}}
\urladdr{\href{https://www.dqliu.cn}{www.dqliu.cn}}

\date{}


\begin{abstract}
We give a new proof of the stable Bernstein theorem in $\mathbf{R}^4$ using the index theory of Callias operators.
\end{abstract}
\maketitle

\section{Introduction}

A two-sided minimal immersion $M^n\to\sbmR^{n+1}$ of a manifold without boundary is stable if
\begin{equation}\label{stability}
 \int_M |A|^2\varphi^2\sbmdv\le \int_M |\nabla\varphi|^2\sbmdv
 \qquad (\varphi\in C_c^\infty(M)),
\end{equation}
where $g$ is the induced metric and $A$ is the second fundamental form. The stable Bernstein problem asks for which $n$ every complete, connected, two-sided stable minimal hypersurface without boundary in $\sbmR^{n+1}$ is an affine hyperplane (see \cite[Problem~102]{Yau}).

We give a spinor proof of the following theorem of Chodosh and Li \cite[Theorem~1.1]{CL}.

\begin{mainthm}\label{main}
Every complete, connected, two-sided, stable minimal immersion $M^3\to\sbmR^4$ is an isometry onto an affine hyperplane.
\end{mainthm}

The case $n=2$ is due to do Carmo and Peng \cite{dCP}, Fischer-Colbrie and Schoen \cite{FCS}, and Pogorelov \cite{Pog}. For subsequent proofs, see \cite{CM,MSW,S}. Chodosh, Li, Minter, and Stryker \cite{CLMS} proved the theorem for $n=4$. Mazet \cite{Maz} extended their argument to $n=5$ using the spectral volume comparison theorem of Antonelli and Xu \cite{AX}. For $n=6$, Hong, Li, and Wang \cite{HLW} give a proof using Green's functions. For $n\ge7$, smooth counterexamples are given by the leaves of the Hardt--Simon foliation \cite{HS} of the complement of the area-minimizing Simons cone in $\sbmR^8$ \cite{BDG} and their products with Euclidean spaces.

In dimension three, Chodosh and Li first proved Theorem~\ref{main} by studying the level sets of a Green's function \cite{CL}. Their second proof \cite[Theorem~2.1]{CL2} gives a cubic volume bound on the universal cover by constructing a separating surface in the conformal metric of Gulliver and Lawson \cite{GL}. Other proofs use weighted volume comparison \cite[\S2]{CMR}, gradient estimates for the Green kernel \cite[\S2]{CCMMR}, or mixed radial volume comparison \cite[Corollary~1.5]{HW}. Ranieri \cite[Theorem~1.1]{Ran} proves the same conclusion when the left-hand side of \eqref{stability} is multiplied by a fixed $\delta\in(1/3,1)$.

We too prove a cubic volume bound, working directly on the immersed hypersurface. Let $F\colon M^3\to\sbmR^4$ be as in Theorem~\ref{main} and write $V_p(R)$ for the volume of the intrinsic ball $B_R(p)$ about $p\in M$. By the curvature estimate of Schoen, Simon, and Yau \cite[Theorem~2]{SSY}, it suffices to show that $V_p(R)=O(R^3)$.

In his spinor proof of the two-dimensional theorem, Stryker \cite[\S1.3 and Lemma~4.4]{S} passes to the universal cover $\widetilde\Sigma$ of the surface and constructs a degree-one map $\widetilde\Sigma\times\sbmR\to\mathbf{S}^3$ that is constant outside a compact set. Two features of surfaces enter his estimate for the action of this map on two-forms. Nonpositive Gaussian curvature controls radial projection between concentric distance circles on the cover, and a circle of length $\ell$ admits a degree-one map to $\mathbf{S}^1$ with Lipschitz constant $2\pi/\ell$. In dimension three the Gauss equation allows positive sectional curvature. Moreover, a Riemannian two-sphere of large area need not admit a degree-one map to the unit round sphere with small Lipschitz constant.

Instead of constructing a map to a sphere, we prescribe the curvature of the twisting line bundle directly on a band surrounding $B_R(p)$. As its first Chern form we take the flux of a density transported across the band, divided by its total mass. The degree on the outer boundary is then one, while the curvature bound is inversely proportional to the mass.

\subsection{A spectral band inequality}

A band $(V,g_V)$ is a compact Riemannian manifold with smooth boundary decomposed as
\[
 \partial V=\partial_- V\sqcup\partial_+ V,
\]
where each side is a nonempty union of boundary components. The width of $V$ is $w=d_{g_V}(\partial_- V,\partial_+ V)$. When $V$ is oriented, we give both sides the boundary orientation. For $P\in C(V,\sbmR)$, let $\lambda_D(V,P)$ denote the lowest Dirichlet eigenvalue of $-\Delta_{g_V}+P$, with $\Delta=\sbmDiv\nabla$.

\begin{mainthm}\label{band}
Let $(V,g_V)$ be an oriented three-dimensional band of width $w$, and let $\alpha$ be a smooth closed real two-form on $V$ with integral periods. If $\int_{\partial_+ V}\alpha\ne0$, then
\begin{equation}\label{band-bound}
 \lambda_D(V,\sbmSc_{g_V}-8\pi|\alpha|_{g_V})\le\frac{14\pi^2}{5w^2}.
\end{equation}
In particular,
\begin{equation}\label{fluxlower}
 8\pi\|\alpha\|_{L^\infty(V,g_V)}\ge
 \lambda_D(V,\sbmSc_{g_V})-\frac{14\pi^2}{5w^2}.
\end{equation}
\end{mainthm}

The integrality of the periods allows us to choose a Hermitian line bundle $L$ with a unitary connection of curvature $R^L=-2\pi\sbmii\alpha$. The chiral Dirac operator on $\partial_+ V$ twisted by $L|_{\partial_+ V}$ has index $\int_{\partial_+ V}\alpha\ne0$. In dimension three the curvature term in the twisted Lichnerowicz formula has norm $2\pi|\alpha|_{g_V}$, whereas the scalar curvature enters with coefficient $1/4$. This gives the factor $8\pi$ in \eqref{band-bound}.

The coefficient $14/5$ already appears in the spectral band inequality of Hirsch, Kazaras, Khuri, and Zhang \cite[Theorem~1.2]{HKKZ} for $n=3$ and $c=1$. Their $\widehat A$-overtorical hypothesis supplies bundles of arbitrarily small curvature with nonzero boundary index. This allows them to absorb the curvature term in the final estimate \cite[(3.13) and (3.22)]{HKKZ}. In Theorem~\ref{band} we fix the line bundle and its connection and retain the pointwise curvature term in the potential. For a related comass estimate on closed odd-dimensional manifolds, see Cecchini, Hirsch, and Zeidler \cite[Theorem~3.4]{CHZ}.

In Section~\ref{sec:band} we prove Theorem~\ref{band} and show that neither $8\pi$ nor $14/5$ can be decreased with the other fixed, even on bands of the form $\mathbf{S}^2\times I$.

\subsection{Spectral scalar curvature}

By \eqref{fluxlower}, a uniform positive lower bound for $\lambda_D(V,\sbmSc_{g_V})$ forces $\|\alpha\|_{L^\infty(V,g_V)}$ to be bounded away from zero on sufficiently wide bands. In the induced metric, the Gauss equation $\sbmSc_g=-|A|^2$ and stability \eqref{stability} give only
\[
 -\Delta_g+\sbmSc_g\ge0
\]
in the sense of quadratic forms on $M$.

As suggested by Stryker \cite[Remark~1.3]{S}, we use a conformal change of the type introduced by Gulliver and Lawson \cite{GL}. Fix $p\in M$ and $R>0$, and write
\[
 d(x)=d_g(p,x),\qquad r(x)=|F(x)-F(p)|.
\]
We regularize the conformal metric at scale $R$ by setting
\[
 \widetilde{g}=\rho^{-2}g,\qquad \rho=(R^2+r^2)^{1/2}.
\]
Applying \eqref{stability} to $\rho^{-1/2}u$ for $u\in C_c^\infty(M)$ and using the conformal change formula for scalar curvature, we obtain
\[
 -\Delta_{\widetilde{g}}+\sbmSc_{\widetilde{g}}\ge\tfrac74
\]
in the sense of quadratic forms (Lemma~\ref{gap}).

Although the conformal factor depends on the extrinsic distance $r$, we need only the inequality $r\le d$ to estimate both the width and the norm of the twisting form. Indeed, $\sbmarsinh(d/R)$ is $1$-Lipschitz with respect to $\widetilde{g}$. With the inner boundary fixed, we can therefore make the band arbitrarily wide by taking its outer boundary sufficiently far from $p$. On two-forms we have
\[
 |\alpha|_{\widetilde{g}}=(R^2+r^2)|\alpha|_g\le (R^2+d^2)|\alpha|_g.
\]
We therefore seek a closed two-form $\alpha$ with integral periods such that $\int_{\partial_+ V}\alpha=1$ and $|\alpha|_g$ decays at least as fast as $d^{-2}$.

\subsection{Construction of the twisting line bundle}

Let $Y$ be the tangential part of $F-F(p)$, viewed as a vector field on $M$, and let $\Phi_t$ be its flow. Minimality gives $\sbmDiv_g Y=3$, so $\Phi_t$ expands volume by a factor of $e^{3t}$.

Fix $0<m<V_p(R)$. Choose connected compact domains $D$ and $K$ with smooth boundary such that $\overline B_R(p)\subset D^\circ$, $D\subset K^\circ$, and $M\setminus K^\circ$ has no compact component. Set $V=K\setminus D^\circ$. Since $\sbmVol_g(\Phi_{-T}(K))=e^{-3T}\sbmVol_g(K)$, for large $T$ we can choose a smooth density $0\le \psi\le1$ of mass $m$ supported in $B_R(p)\setminus\Phi_{-T}(K)$. Thus at time $T$ the entire mass lies outside $K$.

The transported density and its normalized flux are
\[
 \psi_t=e^{-3t}\psi\circ\Phi_{-t},\qquad
 \alpha=\frac1m\int_0^T \psi_t\,\iota_Y\sbmdd V_g\,\sbmdd t,
\]
where $\iota_Y$ denotes contraction with $Y$. The continuity equation gives $\sbmdd\alpha=(\psi-\psi_T)\,\sbmdd V_g/m$. Thus $\alpha$ is closed on $V$, and $\int_{\partial K}\alpha=1$ by Stokes' theorem. By Lemma~\ref{periods}, $[\partial K]$ generates $H_2(V;\sbmZ)$, so $\alpha|_V$ has integral periods.

Since $|Y|_g\le d$, a trajectory starting in $B_R(p)$ cannot reach $x\in V$ before time $\log(d(x)/R)$. As $\psi_t\le e^{-3t}$, we obtain
\[
 |\alpha(x)|_g\le\frac{d(x)}m\int_{\log(d(x)/R)}^\infty e^{-3t}\,\sbmdd t
 =\frac{R^3}{3m\,d(x)^2}.
\]
In the metric $g_V=\widetilde{g}|_V$ this gives $|\alpha|_{g_V}\le (1+R^2/d^2)R^3/(3m)$, independently of $T$ and of the outer boundary of the band.

For fixed $p$, $R$, and $m$, we carry out this construction on bands whose widths and $g$-distances from $p$ tend to infinity (Section~\ref{sec:flux}). Combining \eqref{fluxlower} in Theorem~\ref{band} with the spectral lower bound $7/4$ and the flux estimate, we find
\[
 \frac74-o(1)\le 8\pi\|\alpha\|_{L^\infty(V,g_V)}
 \le\frac{8\pi R^3}{3m}+o(1).
\]
Passing to the limit and then letting $m\uparrow V_p(R)$ yields
\[
 V_p(R)\le\frac{32\pi}{21}R^3.
\]
This improves the constant in the a priori volume estimate of Chodosh and Li \cite[Theorem~2.1]{CL2}. Using the same flow, we obtain this bound for the full preimage of the ambient ball of radius $R$ about $F(p)$, without any assumption of properness or embeddedness. We prove both volume bounds and deduce Theorem~\ref{main} in Section~\ref{sec:flat}.

\section{Proof of the spectral band inequality}\label{sec:band}

Let $(V,g_V)$ be an oriented three-dimensional band of width $w$. Since every orientable three-manifold is spin, we may fix a spin structure on $V$. We denote its complex spinor bundle by $\slashed{S}_V$ and Clifford multiplication by $c$, with $c(v)^2=-|v|^2$. For a Hermitian line bundle $L$ with unitary connection, let $D_L$ be the twisted spin Dirac operator. Put
\[
 \mu_L=\inf_{0\ne s\in C_c^\infty(V^\circ;\slashed{S}_V\otimes L)}
 \frac{\|D_Ls\|_2^2}{\|s\|_2^2}.
\]

\begin{lemma}\label{dirac}
If $\langle c_1(L),[\partial_+ V]\rangle\ne0$, then $\mu_L\le\pi^2/w^2$.
\end{lemma}

\begin{proof}
On some connected component of $V$, the restriction of $L$ to the positive side has nonzero degree. This component also meets $\partial_- V$, since its total boundary degree is zero. Restricting to it can only increase $w$ and $\mu_L$, so it suffices to treat the connected case.

We use the boundary value problem of Cecchini and Zeidler \cite[Definition~2.3 and Example~2.6]{CZ}. On the graded sum of two copies of $\slashed{S}_V\otimes L$ put
\[
 \mathcal D=\begin{pmatrix}0&D_L\\D_L&0\end{pmatrix},\qquad
 \sigma=\begin{pmatrix}0&-\sbmii\\\sbmii&0\end{pmatrix},\qquad
 \mathcal B_f=\mathcal D+f\sigma,
\]
where $f$ is a real Lipschitz function on $V$. Let $\mathbf c$ be the Clifford action with zero diagonal and both off-diagonal entries equal to $c$. We identify vectors and covectors using $g_V$. For the inward unit normal $\nu$ and $\epsilon=\pm1$ on $\partial_\pm V$, we impose the boundary condition
\[
 \mathbf c(\nu)\sigma u=\epsilon u\qquad\text{on }\partial V.
\]
The endomorphism $\mathbf c(\nu)\sigma=\operatorname{diag}(\sbmii c(\nu),-\sbmii c(\nu))$ preserves the grading. Since $V$ is compact and $\sigma$ is globally defined, every such $f$ is admissible \cite[Lemma~3.8]{CZ}. On the domain of $H^1$ sections satisfying this trace condition, $\mathcal B_f$ is self-adjoint and Fredholm \cite[Lemma~3.2 and Theorem~3.4]{CZ}. Its chiral parts are adjoint to one another. The band index formula \cite[Corollary~3.10]{CZ} gives
\[
 |\sbmInd\mathcal B_f^+|
 =|\langle c_1(L),[\partial_- V]\rangle|
 =|\langle c_1(L),[\partial_+ V]\rangle|\ne0.
\]
Indeed, the degree-two term of $\widehat A(T(\partial_- V))\operatorname{ch}(L|_{\partial_- V})$ is $c_1(L|_{\partial_- V})$, and the boundary degrees sum to zero. Since $\sbmInd\mathcal B_f^+=\dim\ker\mathcal B_f^+-\dim\ker\mathcal B_f^-$, the full operator has nonzero kernel for every such $f$. For the related approach using cylindrical ends, see \cite{Cec,Zei}.

Suppose $\mu_L>\pi^2/w^2$ and choose $\pi/w<k<\sqrt{\mu_L}$. The function
\[
 t=\min\{d_{g_V}(\cdot,\partial_- V),w\}-w/2
\]
is $1$-Lipschitz and equals $\pm w/2$ on $\partial_\pm V$. Since $\pi/(2k)<w/2$, we can choose a smooth function $\theta\colon V\to[0,\pi/2]$ which vanishes on $\{|t|\le\pi/(2k)\}$ and equals $\pi/2$ near $\partial V$. Choose $0<r_0<\pi/(2k)$ so close to $\pi/(2k)$ that $k\tan(kr_0)>\|\nabla\theta\|_\infty$. Following \cite[proof of Lemma~5.5]{Neck}, we truncate the tangent function:
\[
 f=k\tan\!\bigl(k\max\{-r_0,\min\{t,r_0\}\}\bigr).
\]
Then $|\nabla f|\le k^2+f^2$ almost everywhere, $f=\pm k\tan(kr_0)$ where $\pm t\ge r_0$, and $\epsilon f\ge0$ on $\partial V$.

Take $0\ne u\in\ker\mathcal B_f$. Since $\sigma$ is parallel and anticommutes with Clifford multiplication, $\mathcal D(f\sigma u)=\mathbf c(\sbmdd f)\sigma u-f\sigma\mathcal D u$ weakly. Green's formula \cite[(2-3)]{CZ} for the $H^1$ sections $u$ and $f\sigma u$ now gives
\begin{align*}
 0=\|\mathcal B_f u\|_2^2
 &=\|\mathcal D u\|_2^2+
 \int_V\langle u,(f^2+\mathbf c(\sbmdd f)\sigma)u\rangle\sbmdV
 +\int_{\partial V}\epsilon f|u|^2\,\sbmdd S_{g_V}\\
 &\ge\|\mathcal D u\|_2^2+\int_V(f^2-|\nabla f|)|u|^2\sbmdV.
\end{align*}
Here $\mathbf c(\sbmdd f)\sigma$ is self-adjoint and squares to $|\nabla f|^2$. The Leibniz rule gives
\[
 \|\mathcal D u\|_2^2=\|\mathcal D(u\cos\theta)\|_2^2+
 \|\mathcal D(u\sin\theta)\|_2^2-\int_V |\nabla\theta|^2|u|^2\sbmdV.
\]
Since $u\cos\theta$ vanishes near the boundary, the definition of $\mu_L$ applies to both components by $H^1$ approximation. Hence
\[
 0\ge\int_V\bigl(\mu_L\cos^2\theta+f^2-|\nabla f|-|\nabla\theta|^2\bigr)|u|^2\sbmdV.
\]
On $\{|t|\le\pi/(2k)\}$, we have $\theta=0$, so the coefficient is at least $\mu_L-k^2$. On the complement, $f$ is locally constant and the coefficient is at least $k^2\tan^2(kr_0)-\|\nabla\theta\|_\infty^2$. Both lower bounds are positive, contradicting $u\ne0$.
\end{proof}

\begin{proof}[Proof of Theorem~\ref{band}]
Since $\alpha$ has integral periods, its class lifts to $H^2(V;\sbmZ)$. Choose a Hermitian line bundle $L$ with this lift as its first Chern class. With the convention $c_1(L)_{\sbmR}=[\sbmii R^L/(2\pi)]$, the difference between $-2\pi\sbmii\alpha$ and the curvature of any unitary connection on $L$ is exact. Adding an imaginary primitive of this difference gives a connection with $R^L=-2\pi\sbmii\alpha$. Compare \cite[Lemma~4.1]{Sys} for closed manifolds.

The twisted Lichnerowicz formula \cite{LM} reads, with the conventions of \cite[(2-20)]{CZ},
\[
 D_L^2=\nabla^*\nabla+\tfrac14\sbmSc_{g_V}+\mathcal R^L,\qquad
 \mathcal R^L=\sum_{i<j}c(e_i)c(e_j)R^L(e_i,e_j).
\]
In dimension three we can write $\alpha=|\alpha|_{g_V} e^1\wedge e^2$ at each point in a suitable orthonormal coframe. Thus $\|\mathcal R^L\|_{\mathrm{op}}=2\pi|\alpha|_{g_V}$. For every smooth twisted spinor $s$ compactly supported in $V^\circ$ we have
\begin{equation}\label{lich}
 4\|D_Ls\|_2^2\ge 4\|\nabla s\|_2^2+
 \int_V(\sbmSc_{g_V}-8\pi|\alpha|_{g_V})|s|^2\sbmdV.
\end{equation}
Put $u=|s|\in H^1_0(V)$. Choose an orthonormal frame at each point of differentiability of $u$, taking $e_1$ parallel to $\nabla u$ when $\nabla u\ne0$. Then $|\nabla u|\le |\nabla_{e_1}s|$ almost everywhere, since $\nabla u=0$ almost everywhere on $\{s=0\}$. Weighted Cauchy--Schwarz gives
\begin{align*}
 |D_Ls|^2&\le\left(\tfrac13+\tfrac14+\tfrac14\right)
 \left(3|\nabla_{e_1}s|^2+4|\nabla_{e_2}s|^2+4|\nabla_{e_3}s|^2\right)\\
 &\le\tfrac56\left(4|\nabla s|^2-|\nabla u|^2\right).
\end{align*}
Set $P=\sbmSc_{g_V}-8\pi|\alpha|_{g_V}$. Combining the preceding estimate with \eqref{lich}, we obtain
\[
 \lambda_D(V,P)\|s\|_2^2\le\int_V(|\nabla u|^2+Pu^2)\sbmdV
 \le\left(4-\tfrac65\right)\|D_Ls\|_2^2.
\]
Taking the infimum gives $\lambda_D(V,P)\le(14/5)\mu_L$. Since $\langle c_1(L),[\partial_+ V]\rangle=\int_{\partial_+ V}\alpha\ne0$, Lemma~\ref{dirac} gives \eqref{band-bound}. Replacing $|\alpha|_{g_V}$ by its supremum in the Rayleigh quotient gives \eqref{fluxlower}.
\end{proof}

\begin{remark}[Sharpness]
Neither $8\pi$ nor $14/5$ in \eqref{band-bound} can be decreased with the other fixed. Let $I=[t_-,t_+]$ with $t_-<t_+$. Give $V=\mathbf{S}^2\times I$ the product orientation and set $\partial_\pm V=\mathbf{S}^2\times\{t_\pm\}$. Let $\alpha$ be the pullback of the normalized area form of the unit round sphere under the projection onto the first factor. Its integral over each slice with the sphere orientation is one, and each slice generates $H_2(V;\sbmZ)$. On $V=\mathbf{S}^2\times[0,w]$ with the unit round product metric, replacing $8\pi$ by $c$ gives
\[
 \lambda_D(V,\sbmSc_{g_V}-c|\alpha|_{g_V})=\frac{\pi^2}{w^2}+2-\frac{c}{4\pi}.
\]
For $c<8\pi$ this has a positive limit as $w\to\infty$, whereas the right-hand side of \eqref{band-bound} tends to zero.

For the width coefficient, take $I=[\varepsilon,\pi-\varepsilon]$, $0<\varepsilon<\pi/2$, and equip $V=\mathbf{S}^2\times I$ with the warped product metric
\[
 g_V=\phi(t)^2g_{\mathbf{S}^2}+\sbmdd t^2,\qquad \phi(t)=(\sin t)^{3/5}.
\]
Here we use the warping function of \cite[(1.4)]{HKKZ} with $c=1$ and model interval $(0,\pi)$, replacing the flat torus by the round sphere. The width is $w=\pi-2\varepsilon$. Writing $z=\phi'/\phi=\tfrac35\cot t$ gives
\[
 \sbmSc_{g_V}=\frac{2}{\phi^2}-4z'-6z^2,\qquad 8\pi|\alpha|_{g_V}=\frac{2}{\phi^2}.
\]
The positive first Dirichlet eigenfunction is radial by simplicity and rotational invariance. On radial functions $\Delta_{g_V} u=u''+2zu'$. The substitution $v=\phi u$ conjugates the Dirichlet operator to
\[
 -\frac{\sbmdd^2}{\sbmdd t^2}-3z'-5z^2
 =-\frac{\sbmdd^2}{\sbmdd t^2}+\frac95.
\]
The substitution preserves the Dirichlet conditions since $\phi>0$ on $I$. The first eigenvalue is therefore $\pi^2/w^2+9/5$, and
\[
 \frac{w^2}{\pi^2}\lambda_D(V,\sbmSc_{g_V}-8\pi|\alpha|_{g_V})
 =1+\frac{9w^2}{5\pi^2}\longrightarrow\frac{14}{5}
 \qquad (\varepsilon\downarrow0).
\]
\end{remark}

\section{Integral periods}\label{sec:periods}

Let $F\colon M^3\to\sbmR^4$ be as in Theorem~\ref{main}. We orient $M$ by a choice of unit normal along $F$. Since $\Delta_g|F|^2=6$, $M$ is noncompact.

In Section~\ref{sec:flux} we construct a two-form $\alpha$ on $M$ which is closed on a band $V=K\setminus D^\circ$ and satisfies $\int_{\partial K}\alpha=1$. To prove that $\alpha|_V$ has integral periods, it suffices to show that $[\partial K]$ generates $H_2(V;\sbmZ)$.

\begin{lemma}\label{periods}
Let $D$ and $K$ be connected compact domains in $M$ with smooth boundary and $D\subset K^\circ$. Suppose that every component of $M\setminus K^\circ$ is noncompact. Give $V=K\setminus D^\circ$ the induced orientation and set
\[
 \partial_- V=-\partial D,\qquad \partial_+ V=\partial K.
\]
Then $H_2(V;\sbmZ)\cong\sbmZ$, and $[\partial_+ V]=-[\partial_- V]$ generates this group.
\end{lemma}

\begin{proof}
By completeness and \eqref{stability}, Fu's vanishing theorem \cite[Corollary~1.2]{Fu} applies with $n=3$ and $\delta=1>4/9$. Thus $H_c^1(M;\sbmR)=0$ by the de Rham theorem with compact supports. Since $M$ is connected and noncompact, $H_c^0(M;\sbmR/\sbmZ)=0$. The coefficient sequence $0\to\sbmZ\to\sbmR\to\sbmR/\sbmZ\to0$ gives an injection $H_c^1(M;\sbmZ)\hookrightarrow H_c^1(M;\sbmR)$, so $H_2(M;\sbmZ)=0$ by Poincar\'e duality.

Put $E=M\setminus K^\circ$. We use ordinary homology with integer coefficients. Excise from $V$ an open set whose closure lies in $V^\circ$ and whose complement in $V$ consists of disjoint closed collars of $\partial D$ and $\partial K$. Retraction of the collars gives
\[
 H_3(M,V)\cong H_3(D,\partial D)\oplus H_3(E,\partial E)\cong\sbmZ\oplus0.
\]
The first summand is generated by $[D,\partial D]$. The second is isomorphic to $H_c^0(E)$ by Poincar\'e--Lefschetz duality and vanishes since $E$ has no compact component. As $H_3(M)=H_2(M)=0$, the exact sequence of the pair gives an isomorphism
\[
 \partial\colon H_3(M,V)\longrightarrow H_2(V),\qquad
 [D,\partial D]\longmapsto[\partial D].
\]
Finally, $[\partial K]-[\partial D]=[\partial V]=0$ in $H_2(V;\sbmZ)$, so $[\partial_+ V]=[\partial K]=[\partial D]=-[\partial_- V]$.
\end{proof}

\section{A conformal band and a transported flux}\label{sec:flux}

Fix $p\in M$ and $R>0$. Write
\[
 d(x)=d_g(p,x),\qquad r(x)=|F(x)-F(p)|,\qquad Y=\nabla_g(r^2/2).
\]
Under $\sbmdd F$, the field $Y$ corresponds to the tangential part of $F-F(p)$. Minimality gives $\Delta_g r^2=6$, whence
\begin{equation}\label{field}
 \sbmDiv_gY=3,\qquad |Y|_g\le r\le d.
\end{equation}
Set $\rho=(R^2+r^2)^{1/2}$ and $\widetilde{g}=\rho^{-2}g$.

\begin{lemma}\label{gap}
In the sense of quadratic forms on $M$,
\[
 -\Delta_{\widetilde{g}}+\sbmSc_{\widetilde{g}}\ge\tfrac74.
\]
\end{lemma}

\begin{proof}
Put $\ell=\log\rho$. Since $\nabla_g\rho=Y/\rho$, it follows from \eqref{field} that $|\nabla_g\rho|_g\le1$ and
\[
 \rho^2\Delta_g\ell=3-2|\nabla_g\rho|_g^2,\qquad
 \rho^2|\nabla_g\ell|_g^2=|\nabla_g\rho|_g^2.
\]
The conformal change formula in dimension three gives
\begin{align*}
 \sbmSc_{\widetilde{g}}&=\rho^2(\sbmSc_g+4\Delta_g\ell-2|\nabla_g\ell|_g^2)\\
 &=\rho^2\sbmSc_g+12-10|\nabla_g\rho|_g^2.
\end{align*}
For $u\in C_c^\infty(M)$, substitute $\varphi=\rho^{-1/2}u$ in \eqref{stability}. Using $\sbmSc_g=-|A|^2$ and $\sbmdd V_{\widetilde{g}}=\rho^{-3}\sbmdd V_g$, we obtain
\begin{align*}
 0&\le\int_M\bigl(|\nabla_g(\rho^{-1/2}u)|_g^2+\rho^{-1}\sbmSc_g u^2\bigr)\sbmdv\\
  &=\int_M\bigl[|\nabla_{\widetilde{g}}u|_{\widetilde{g}}^2+
   \bigl(\rho^2\sbmSc_g+\tfrac32-\tfrac54|\nabla_g\rho|_g^2\bigr)u^2\bigr]\sbmdtildeg.
\end{align*}
Indeed, integrating the mixed term by parts adds $\rho^2(\Delta_g\ell-|\nabla_g\ell|_g^2)/2$ to the potential, and the square of the derivative of the conformal factor contributes $\tfrac14|\nabla_g\rho|_g^2$. The difference between $\sbmSc_{\widetilde{g}}$ and the resulting potential is
\[
 \frac{21}{2}-\frac{35}{4}|\nabla_g\rho|_g^2\ge\frac74.\qedhere
\]
\end{proof}

Let $\Phi_t$ be the flow of $Y$. Along each trajectory the intrinsic distance from $p$ is locally Lipschitz, and the absolute value of its derivative is at most the distance itself almost everywhere by \eqref{field}. Gronwall's inequality and the divergence identity give
\begin{equation}\label{flowbounds}
 d(\Phi_t(x))\le e^{|t|}d(x),\qquad
 \Phi_t^*\sbmdd V_g=e^{3t}\sbmdd V_g.
\end{equation}
The first bound confines the trajectory to a closed intrinsic ball on every bounded time interval. Such balls are compact by Hopf--Rinow, so $\Phi_t$ exists for all $t\in\sbmR$.

\begin{proposition}\label{transport}
For every integer $j\ge2$ and every $0<m<V_p(R)$ there exist a band $V\subset M\setminus B_{jR}(p)$ of width $w>j$ with respect to $g_V=\widetilde{g}|_V$ and a smooth closed two-form $\alpha$ on $V$ with integral periods such that
\begin{equation}\label{upper}
 \int_{\partial_+ V}\alpha=1,\qquad
 \|\alpha\|_{L^\infty(V,g_V)}\le \frac{(1+j^{-2})R^3}{3m}.
\end{equation}
\end{proposition}

\begin{proof}
Choose $S>2jR$ so large that $\sbmarsinh(S/R)-\sbmarsinh(2j)>j$. Take connected compact smooth domains $D$ and $K$ with
\[
 \overline B_{jR}(p)\subset D^\circ\subset D\subset B_{2jR}(p),
 \qquad \overline B_S(p)\subset K^\circ.
\]
For each closed ball take a smooth cutoff equal to one on the ball and supported in a larger ball, using $B_{2jR}(p)$ for the first support. At a regular value in $(0,1)$ take the component of the closed superlevel set containing $p$. It contains the whole ball by connectedness. Adjoin to $K$ the closures of the relatively compact components of $M\setminus K$. There are only finitely many, since each meets an exterior collar of a boundary component. The enlarged domain has smooth boundary and satisfies the hypothesis of Lemma~\ref{periods}.

Let $V=K\setminus D^\circ$ with $\partial_- V=-\partial D$ and $\partial_+ V=\partial K$ as in Lemma~\ref{periods}. Along any piecewise smooth curve $\gamma$ in $V$ we have almost everywhere
\[
 \left|\frac{\sbmdd}{\sbmdd t}\sbmarsinh\frac{d(\gamma(t))}{R}\right|
 \le\frac{|\dot\gamma|_g}{\sqrt{R^2+d(\gamma(t))^2}}
 \le |\dot\gamma|_{g_V}.
\]
Thus the width of $(V,g_V)$ is at least $\sbmarsinh(S/R)-\sbmarsinh(2j)>j$, since $d<2jR$ on $\partial_- V$ and $d>S$ on $\partial_+ V$.

With $K$ fixed, choose $T>0$ sufficiently large that
\[
 \sbmVol_g(\Phi_{-T}(K))=e^{-3T}\sbmVol_g(K)<V_p(R)-m.
\]
The open set $B_R(p)\setminus\Phi_{-T}(K)$ has volume greater than $m$. By inner regularity it contains a compact subset of volume greater than $m$. Choose a smooth cutoff in this open set equal to one on the compact subset and rescale it to obtain
\[
 \psi\in C_c^\infty\bigl(B_R(p)\setminus\Phi_{-T}(K)\bigr),\qquad
 0\le \psi\le1,\qquad \int_M \psi\sbmdv=m.
\]
Extend $\psi$ by zero to $M$ and set
\begin{equation}\label{flow}
 \psi_t=e^{-3t}\psi\circ\Phi_{-t},\qquad
 \alpha=\frac1m\int_0^T \psi_t\,\iota_Y\sbmdd V_g\,\sbmdd t.
\end{equation}
The form $\alpha$ is smooth on $M$, and the continuity equation $\partial_t \psi_t+\sbmDiv_g(\psi_tY)=0$ gives
\[
 \sbmdd\alpha=\frac{\psi-\psi_T}{m}\,\sbmdd V_g.
\]
Since $\sbmsupp \psi\subset D^\circ$ and $\sbmsupp \psi_T=\Phi_T(\sbmsupp \psi)$ is disjoint from $K$, the form is closed near $V$. Stokes' theorem gives
\[
 \int_{\partial_+ V}\alpha=\frac1m\int_K(\psi-\psi_T)\sbmdv=1.
\]
By Lemma~\ref{periods}, $[\partial_+ V]$ generates $H_2(V;\sbmZ)$. Hence $\alpha|_V$ has integral periods.

If $x\in V$ and $\psi_t(x)\ne0$ for some $t\in[0,T]$, then $\Phi_{-t}(x)\in B_R(p)$. By \eqref{flowbounds}, $d(x)<e^tR$, so only times $t>\log(d(x)/R)$ contribute to \eqref{flow}. Since $0\le \psi_t\le e^{-3t}$ and $|\iota_Y\sbmdd V_g|_g=|Y|_g\le d$, we have
\begin{equation}\label{decay}
 |\alpha(x)|_g\le\frac{d(x)}m\int_{\log(d(x)/R)}^\infty e^{-3t}\,\sbmdd t
 =\frac{R^3}{3m\,d(x)^2}.
\end{equation}
Since $g_V=\rho^{-2}g|_V$, we have $|\alpha|_{g_V}=\rho^2|\alpha|_g$. Using $r\le d$ and $d\ge jR$ on $V$, we obtain from \eqref{decay}
\[
 |\alpha|_{g_V}\le\frac{R^2+d^2}{d^2}\frac{R^3}{3m}
 \le\frac{(1+j^{-2})R^3}{3m}.
\]
\end{proof}

\section{Volume growth and flatness}\label{sec:flat}

\begin{proposition}\label{prop:volume}
Under the hypotheses of Theorem~\ref{main}, for every $p\in M$ and $R>0$,
\begin{equation}\label{volume}
 V_p(R)\le \sbmVol_g\!\left(F^{-1}(B_R^{\sbmR^4}(F(p)))\right)
 \le \frac{32\pi}{21}R^3.
\end{equation}
In particular, $F$ is proper.
\end{proposition}

\begin{proof}
Fix $p\in M$, $R>0$, and $0<m<V_p(R)$. For each integer $j\ge2$ choose $V$ and $\alpha$ as in Proposition~\ref{transport}. Extending compactly supported test functions on $V^\circ$ by zero, we get $\lambda_D(V,\sbmSc_{g_V})\ge7/4$ from Lemma~\ref{gap}. Since $w>j$, \eqref{fluxlower} and \eqref{upper} yield
\[
 \frac74-\frac{14\pi^2}{5j^2}
 \le 8\pi\|\alpha\|_{L^\infty(V,g_V)}
 \le \frac{8\pi(1+j^{-2})R^3}{3m}.
\]
Letting $j\to\infty$ and then $m\uparrow V_p(R)$ gives
\begin{equation}\label{growth}
 V_p(R)\le\frac{32\pi}{21}R^3.
\end{equation}

The passage from \eqref{growth} to \eqref{volume} is a special case of Florit-Simon's comparison theorem \cite[Theorem~1.1]{FS}. We give a direct argument using the flow of $Y$. Write $\Omega_R(p)=\{x\in M:r(x)<R\}$. Along each trajectory,
\[
 \frac{\sbmdd}{\sbmdd t}r^2(\Phi_t(x))=2|Y|_g^2(\Phi_t(x))\le 2r^2(\Phi_t(x)),
\]
so $r(\Phi_t(x))\le e^t r(x)$ for $t\ge0$. Fix $a>0$ and set $E_a=\Omega_R(p)\cap B_a(p)$. For $x\in E_a$, the speed bound $|Y|_g\le r$ gives
\[
 d(\Phi_t(x))\le d(x)+\int_0^t |Y|_g(\Phi_u(x))\,\sbmdd u
 <a+(e^t-1)R.
\]
By the Jacobian formula in \eqref{flowbounds} and the intrinsic bound \eqref{growth},
\[
 \sbmVol_g(E_a)\le e^{-3t} V_p\bigl(a+(e^t-1)R\bigr)
 \le \frac{32\pi}{21}\bigl(R+e^{-t}(a-R)\bigr)^3.
\]
Let $t\to\infty$ with $a$ fixed, then let $a\to\infty$. Since $E_a$ exhausts $\Omega_R(p)$ and $B_R(p)\subset\Omega_R(p)$, this proves \eqref{volume}.

For any $x\in M$, center the field at $x$ and apply \eqref{flowbounds} to $B_{e^{-t}}(x)$. Its image at time $t\ge0$ lies in $B_1(x)$, so $V_x(1)\ge e^{3t}V_x(e^{-t})$. Letting $t\to\infty$ gives $V_x(1)\ge4\pi/3$. If the preimage of a compact set were noncompact, it would be closed and unbounded by Hopf--Rinow. It would contain infinitely many points at pairwise intrinsic distance greater than two. Since $F$ does not increase distances, their disjoint unit balls would lie in $\Omega_{R_0}(p)$ for some finite $R_0$, contrary to \eqref{volume}.
\end{proof}

The factor $8/7$ relative to Euclidean volume in \eqref{volume} comes from the spectral lower bound $7/4$ and the flux estimate \eqref{upper}, since the width term in \eqref{fluxlower} vanishes as $j\to\infty$.

\begin{proof}[Proof of Theorem~\ref{main}]
Fix $p\in M$. Since the ambient space is Euclidean, the integral curvature estimate of Schoen, Simon, and Yau \cite[p.~283]{SSY} gives
\[
 \int_{B_{R/2}(p)}|A|^4\sbmdv\le \frac{C}{R^4}V_p(R)
\]
for every $R>0$, where $C$ is a universal constant.

By Proposition~\ref{prop:volume},
\[
 \frac{V_p(R)}{R^4}\le\frac{32\pi}{21R}\longrightarrow0
 \qquad(R\to\infty).
\]
It follows that $A\equiv0$.

The unit normal is therefore constant, so $F$ is a local isometry into an affine hyperplane. By completeness, $F$ is a covering of this hyperplane. Since $M$ is connected and the hyperplane is simply connected, $F$ is an isometry.
\end{proof}

By Theorem~\ref{main}, both volumes in \eqref{volume} equal $(4\pi/3)R^3$.

\section*{Acknowledgements}
This work was partially supported by the National Natural Science Foundation of China (12501064), the China Postdoctoral Science Foundation (2025M773075, 2025T002TJ, GZC20252016) and the Nankai Zhide Foundation.

\section*{AI Disclosure}
During the preparation of this work, the author used ChatGPT (OpenAI) in order to review parts of the proofs, check calculations, and edit the language of the manuscript. The author takes full responsibility for the mathematical content of the paper.

\end{document}